\documentclass[11pt]{article}
\usepackage[T1]{fontenc}
\usepackage{lmodern,amsmath,amssymb,amsthm}
\usepackage[margin=1.05in]{geometry}
\usepackage{microtype,needspace}
\usepackage[hidelinks]{hyperref}
\newtheorem{theorem}{Theorem}
\newtheorem{corollary}{Corollary}
\newtheorem{lemma}{Lemma}[section]

\title{Unbounded Section Indices and Stabilizer Abelianizations in Iterated Monodromy}
\author{Wayne Peng\\[.4em]
\small Department of Mathematics, National Central University\\
\small \texttt{junwen.wayne.peng@math.ncu.edu.tw}}
\date{}
\hypersetup{pdftitle={Unbounded Section Indices and Stabilizer Abelianizations in Iterated Monodromy},
  pdfauthor={Wayne Peng},pdflang={en}}

\begin{document}
\maketitle

\begin{abstract}
Let \(f\) be a postcritically finite rational map over \(\mathbb C\).
We prove that if the first-level section indices of its geometric
iterated monodromy group are unbounded, then at some fixed level the
abelianization orders of the pointwise stabilizers tend to infinity
in the finite-level quotients. Equivalently, if every open subgroup
of the closed geometric iterated monodromy group has finite
continuous abelianization, then the group is branch. Over a number
field, the result gives the converse to Fari\~na-Asategui's
finiteness theorem for the constants in the iterated splitting tower.
\end{abstract}



\section{Introduction}

Let \(f\in\mathbb C(z)\) have degree \(d\geq 2\). We write \(f^n\)
for the \(n\)-fold iterate and put \(f^0=\mathrm{id}\).
Suppose \(f\) is postcritically finite (PCF), so that the set
\[
 P_f=\{f^j(c): c\text{ is a critical point of }f,\ j\geq 1\}
\]
is finite. For an indeterminate \(t\), let \(E_n\) be the splitting
field of \(f^n(z)-t\) over \(\mathbb C(t)\), where the equation is
understood after clearing denominators. The preimages of \(t\) form a
rooted \(d\)-ary tree with parent map \(z\mapsto f(z)\).
Write \(G_n=\operatorname{Gal}(E_n/\mathbb C(t))\), with \(G_0=1\), and
\(G=\varprojlim_n G_n\) for the closed geometric iterated monodromy
group. It acts on the full tree.

Choose monodromy labels on the tree as in Section~\ref{sec:preliminaries},
so that sections of elements of \(G\) again lie in \(G\).
Put \(S_m=\ker(G\to G_m)\) and \(S_{m,n}=\ker(G_n\to G_m)\)
for \(n\geq m\). Let \(H_n\leq G_n^d\) be the set of tuples obtained by
taking the first-level sections of an element of \(S_1\) and restricting
each section to level \(n\). We consider
\[
 I_n=[G_n^d:H_n]\quad(n\geq1),\qquad
 a_{m,n}=|S_{m,n}^{\mathrm{ab}}|\quad(n\geq m).
\]
The index \(I_n\) measures the constraints on simultaneous sections
at level \(n\). For fixed \(m\), the sequence \(a_{m,n}\) records the
abelianization of the level-\(m\) stabilizer on successively larger
finite trees. In particular \(a_{0,n}=|G_n^{\mathrm{ab}}|\).
Does unboundedness of \(I_n\) force growth in one fixed-level sequence?

\Needspace{5\baselineskip}
\begin{theorem}[Fixed-level abelianization growth]
\label{thm:fixed-level-growth}
Let \(f\in\mathbb C(z)\) be PCF of degree \(d\geq2\).
If \(I_n\) is unbounded, there is a fixed \(m\geq0\) for which
\[
 a_{m,n}\longrightarrow\infty\qquad(n\longrightarrow\infty).
\]
Equivalently, if every open subgroup of \(G\) has finite continuous
abelianization, then \(G\) is branch.
\end{theorem}

A profinite group has \emph{FAb} if every open subgroup has finite
continuous abelianization. A level-transitive group is \emph{branch}
if at each level the subgroup generated by the rigid vertex
stabilizers has finite index. For the geometric monodromy action,
boundedness of \(I_n\) is equivalent to branching, and boundedness of
\(a_{m,n}\) in \(n\) for every fixed \(m\) is equivalent to FAb
(Lemma~\ref{lem:finite-level-criteria}). We prove
Theorem~\ref{thm:fixed-level-growth} in its group-theoretic form.

The proof uses intersections of two splitting towers associated with a
generic preimage. We show that under FAb the degrees of these
intersections are uniformly bounded. We first enlarge the normal
subgroup attached to the intersection until it is closed under
sections. A fixed just infinite quotient and the restricted Burnside
theorem control this enlargement. The orbits of the resulting subgroup
give rational semiconjugacies of growing degree. Pakovich's finiteness
theorem forces one of them to factor through \(f\), which gives
transitivity on every level \cite[Theorem~1.1]{pakovich-semiconjugate}.
We then use the uniform bound to rule out infinite common quotients of
pairs of sections. An infinite pair quotient would give infinitely
many distinct components of \(f^n(x)=f^n(y)\) of bounded bidegree,
contrary to finiteness of local Julia symmetries
\cite[Corollary~2.4]{dujardin-favre-gauthier}.

For the arithmetic consequence, take \(f\in K(z)\) over a number
field and let \(C_\infty\) be the union of the constant fields of
the splitting fields of \(f^n(z)-t\) over \(K(t)\).
Fari\~na-Asategui proved that branching of the geometric group implies
\([C_\infty:K]<\infty\) \cite[Theorem~2(ii)]{farina-asategui}.
Theorem~\ref{thm:fixed-level-growth} and Katz--Lang finiteness give
the converse. The proof of the corollary is in
Section~\ref{sec:constant-fields}.

\begin{corollary}[Constant-field growth]
\label{cor:arithmetic-growth}
Let \(f\in K(z)\) be PCF of degree at least two, where \(K\) is a
number field. The three conditions below are equivalent.
\begin{enumerate}
\item \(I_n\) is unbounded.
\item \(a_{m,n}\to\infty\) as \(n\to\infty\) for some fixed \(m\geq0\).
\item \([C_\infty:K]=\infty\).
\end{enumerate}
\end{corollary}

\section{Finite-level criteria}
\label{sec:preliminaries}

Fix a base point outside \(P_f\) and identify its iterated preimage
tree with the generic preimage tree by local inverse branches. The
group \(G\) is the closure of the image of the fundamental group of
\(\mathbb P^1(\mathbb C)\setminus P_f\) acting by path lifting
\cite{nekrashevych-ssg}. In particular \(G\) is topologically finitely
generated and transitive at each level. Connecting paths label every
subtree by the full tree. For a vertex \(v\), the section \(g|_v\)
is the induced map from the subtree at \(v\) to the subtree at
\(g(v)\) in these coordinates. The sections of elements of \(G\)
lie in \(G\) by path lifting and continuity. The section map
\(g\mapsto g|_v\) is a homomorphism on the vertex stabilizer
\(V_v=\{g\in G:g(v)=v\}\). At the first level it is onto. Indeed,
the vertex stabilizer is the image of the fundamental group of the
punctured source sphere
\(\mathbb P^1(\mathbb C)\setminus f^{-1}(P_f)\).
After filling the punctures outside \(P_f\), the section map is
induced by the surjection to the fundamental group of
\(\mathbb P^1(\mathbb C)\setminus P_f\).

Write \(H\leq G^d\) for the first-level section image of \(S_1\).
This image is closed, and its image in \(G_n^d\) is \(H_n\).
The action on level \(n+1\) identifies \(H_n\) with the kernel of
\(G_{n+1}\to G_1\). Indeed, a first-level-fixing automorphism is
determined on level \(n+1\) by its sections restricted to level \(n\).
Consequently
\[
 I_n=\frac{|G_1|\,|G_n|^d}{|G_{n+1}|}.
\]

For a vertex \(v\), the rigid stabilizer \(\operatorname{Rist}_G(v)\)
consists of the elements acting trivially outside the subtree at
\(v\). Write \(\operatorname{Rist}_G(r)\) for the product of the
rigid stabilizers of the vertices at level \(r\).
We take continuous abelianization for all profinite groups.

\begin{lemma}[Finite-level criteria]
\label{lem:finite-level-criteria}
The following hold.
\begin{enumerate}
\item \(I_n\) is bounded if and only if \(H\) is open in \(G^d\).
These conditions are equivalent to \(G\) being branch.
\item For every fixed \(m\), the sequence \(a_{m,n}\) is nondecreasing
and is bounded if and only if \(S_m^{\mathrm{ab}}\) is finite.
In particular, \(G\) has FAb if and only if \(a_{m,n}\) is bounded in
\(n\) for every fixed \(m\).
\end{enumerate}
\end{lemma}

\begin{proof}
The preimage of \(H_n\) in \(G^d\) is \(HS_n^d\), so
\(I_n=[G^d:HS_n^d]\). These subgroups decrease to \(H\).
Any finite collection of distinct cosets of \(H\) remains distinct
modulo \(HS_n^d\) for all sufficiently large \(n\).
Thus \(\sup_n I_n=[G^d:H]\), with an infinite index interpreted as
unboundedness.

If \(H\) is open, choose \(m\) with \(S_m^d\leq H\). For each
\(u\in S_m\) and each first-level vertex \(v\), the tuple with \(u\)
at \(v\) and trivial sections elsewhere has a parent in \(S_1\).
This parent belongs to \(S_{m+1}\leq S_m\), so the insertion can be
repeated to support \(u\) at any vertex of level \(r\). Every element
of \(S_{m+r}\) has sections in \(S_m\) at level \(r\). Inserting
these sections separately and taking their product reconstructs the
original element. Hence
\(S_{m+r}\leq\operatorname{Rist}_G(r)\), which proves branching.

Conversely, if \(G\) is branch then \(\operatorname{Rist}_G(1)\)
has finite index in \(S_1\). Its section image is a product of its
coordinate images, and it has finite index in \(H\). Each projection
of \(H\) is open in \(G\), because \(S_1\) has finite index in the
corresponding first-level vertex stabilizer, whose section map is
onto. Each coordinate image of \(\operatorname{Rist}_G(1)\) is
therefore open in \(G\). Their product is open in \(G^d\) and is
contained in \(H\).

For the abelianizations, \(S_{m,n}\cong S_m/S_n\), and the maps between
the finite abelianizations are onto. Every finite continuous abelian
quotient of \(S_m\) factors through one of these abelianizations since
the subgroups \(S_n\), \(n\geq m\), form a neighborhood basis.
Thus \(S_m^{\mathrm{ab}}\cong\varprojlim_{n\geq m}S_{m,n}^{\mathrm{ab}}\).
The orders in this inverse limit are nondecreasing, and they are
bounded exactly when the limit is finite. Every open subgroup \(L\)
of \(G\) contains some \(S_m\), and
\[
 S_m^{\mathrm{ab}}\longrightarrow L^{\mathrm{ab}}
 \longrightarrow (L/S_m)^{\mathrm{ab}}\longrightarrow 1
\]
is exact. This gives the criterion for FAb.
\end{proof}

For the rest of the geometric argument all function fields are
over \(\mathbb C\). Put \(E_\infty=\bigcup_n E_n\).
Call \(f\) \emph{special} if it is a Lattès map or is Möbius
conjugate to a power map \(z\mapsto z^{\pm d}\) or a signed
Chebyshev map \(\pm T_d\).

\section{Normal subgroups and just infinite quotients}

\begin{lemma}[Just infinite quotients]\label{lem:just-infinite-quotient}
Let \(Q\) be a continuous quotient of an open subgroup of \(G\). Then every
composition factor of every finite continuous quotient of an open
subgroup of \(Q\) has order at most \(d!\). If \(Q\) is infinite,
it has a just infinite continuous quotient, that is, an infinite
quotient whose nontrivial closed normal subgroups are open.
\end{lemma}

\begin{proof}
Every finite continuous quotient of a closed subgroup of \(G\) factors
through its image on some finite level. In the automorphism group of
the truncated \(d\)-ary tree, the kernel between consecutive levels
is a direct product of copies of \(\operatorname{Sym}(d)\). Any
subgroup of such a product has a normal series from successive
coordinate kernels, with factors isomorphic to subgroups of
\(\operatorname{Sym}(d)\). Intersecting the level filtration with the
finite-level image gives the bound \(d!\) on its composition factors,
which passes to its quotients. Pulling an open subgroup of \(Q\) back
to \(G\) proves the stated bound for its finite quotients.

Every open subgroup of \(Q\) is topologically finitely generated,
because its preimage is open in the topologically finitely generated
group \(G\). A maximal proper closed normal subgroup of an open
subgroup of \(Q\) is the kernel of a finite simple quotient. Up to
isomorphism there are only finitely many simple groups of order at
most \(d!\), and a continuous homomorphism to any one of them is
determined by the images of finitely many topological generators.
Thus every open subgroup of \(Q\) has only finitely many maximal
proper closed normal subgroups.

Let \(Q\) be infinite and let \(L\) be the closure of the union of a
chain of infinite-index closed normal subgroups of \(Q\). If \(L\)
were open, every member of the chain would be proper and normal in
\(L\), hence contained in the kernel of a finite simple quotient of \(L\).
The finite sets of such kernels containing the chain
members are nested and nonempty. One maximal subgroup therefore
contains the whole union and its closure \(L\), a contradiction.
Thus \(L\) has infinite index. Zorn's lemma gives a maximal
infinite-index closed normal subgroup of \(Q\), and the corresponding
quotient is just infinite.
\end{proof}

\begin{lemma}[Level-transitive normal subgroups]
\label{lem:level-transitive-normal-open}
If \(G\) has FAb, then
every closed normal subgroup of \(G\) acting transitively on every
level is open.
\end{lemma}

\begin{proof}
Suppose \(N\) is such a subgroup of infinite index.
By Lemma~\ref{lem:just-infinite-quotient}, there is a continuous
surjection \(\phi:G\twoheadrightarrow Q\) onto a just infinite group
that kills \(N\). The group \(Q\) has FAb, since each of its open
subgroups is a quotient of an open subgroup of \(G\).

For a vertex \(v\) at level \(n\geq1\), let \(G_v\) be its stabilizer
in \(G\) and \(K_v=\ker(\operatorname{sec}_v|_{G_v})\). Put
\(K_{v,n}=K_v\cap S_n\). Conjugation by \(G\) permutes the
\(K_{v,n}\), and \(N\) permutes them transitively while \(\phi(N)=1\).
Their images are therefore equal to one closed normal subgroup of
\(Q\), say \(B\). Each \(K_{v,n}\) is normal in \(S_n\), and the
intersection over all \(v\) at level \(n\) is trivial. A left-normed
commutator with one entry from each \(K_{v,n}\) lies in this
intersection. Every left-normed commutator of length \(d^n\) in
\(B\) thus vanishes, so \(B\) is nilpotent.
If \(B\) were nontrivial, its center would be a nontrivial closed
normal subgroup of \(Q\), and hence open. This would give an
infinite open abelian subgroup of \(Q\), contrary to FAb.
Thus \(\phi(K_{v,n})=1\) for every \(v,n\).

It follows that \(\phi(K_v)\) is finite and normal in the open
subgroup \(\phi(G_v)\). In \(Q\), the centralizer of any open
normal subgroup \(U\) is trivial. Otherwise this centralizer
would be open by just infiniteness, and its intersection with
\(U\) would be open and abelian. Taking the normal core shows that
the centralizer of any open subgroup of \(Q\) is trivial as well.
The conjugation action of \(\phi(G_v)\) on \(\phi(K_v)\) has open
kernel, so \(\phi(K_v)=1\).

For \(p\in P_f\), let \(a_p\) be a meridian about \(p\) and
\(w(p)\) the order of \(\phi(a_p)\), with \(w(p)=\infty\) when the
order is infinite. Let \(x\notin P_f\) satisfy \(f^n(x)=p\), and
put \(e=\deg_x(f^n)\). In the covering obtained by puncturing
\(f^n\) over \(P_f\), the loop \(a_p^e\) lifts about \(x\) on a
sheet \(v\) in the inertia cycle of \(x\). The lifted meridian is
trivial after filling the punctures outside \(P_f\). Thus
\(a_p^e\) has trivial section at \(v\), up to the choice of based
meridian, and \(\phi(a_p^e)=1\). In particular each unmarked
preimage has local degree divisible by \(w(p)\), and there are
no unmarked preimages if \(w(p)=\infty\).

Write \(D=d^n\), and let \(b_p\) and \(u_p\) count the preimages of
\(p\) under \(f^n\) inside and outside \(P_f\), respectively. All
branch values lie in \(P_f\), so Riemann--Hurwitz gives
\[
 2D-2=\sum_{p\in P_f}(D-b_p-u_p).
\]
Forward invariance gives \(\sum_p b_p=|P_f|\), and the local degree
bound gives \(u_p\leq D/w(p)\) with \(1/\infty=0\). Hence
\[
 D\left(-2+\sum_{p\in P_f}\left(1-\frac{1}{w(p)}\right)\right)
 \leq |P_f|-2.
\]
Letting \(n\) grow shows that the weighted sphere with weights
\(w(p)\) has nonnegative orbifold Euler characteristic.

The meridians generate the sphere group with product one, and adding
the relations \(a_p^{w(p)}=1\) at the finite weights gives the
orbifold presentation. After omitting weights \(1\), the group is
cyclic if at most two weights remain. Among signatures with
at least three weights and nonnegative Euler characteristic, the
only one with an infinite weight is \((2,2,\infty)\), whose group is
infinite dihedral. The signatures with finite weights are spherical
or Euclidean. Their groups are finite or virtually abelian,
respectively. In every case the orbifold group is virtually
abelian, and its image is dense in \(Q\). The closure of the image
of a finite-index abelian subgroup is therefore open and abelian
in \(Q\), contradicting FAb.
\end{proof}

\section{Pairwise section quotients}

\begin{lemma}[Isolating coordinates by commutators]
\label{lem:isolate-coordinates}
Let \(G\) be profinite and let \(U\leq G\) and \(L\leq G^d\) be
closed, with \(d\geq2\). Suppose that for any distinct coordinates
\(i,j\) and any \(u\in U\), some tuple in \(L\) has entries \(u\)
at \(i\) and \(1\) at \(j\). Then \(\gamma_{d-1}(U)^d\leq L\), where
\(\gamma_1(U)=U\) and \(\gamma_{\ell+1}(U)=\overline{[\gamma_\ell(U),U]}\)
define the closed lower central series. If \(U^{\mathrm{ab}}\) is
finite, all the quotients \(\gamma_\ell(U)/\gamma_{\ell+1}(U)\) are
finite, so \(\gamma_{d-1}(U)\) is open in \(U\).
\end{lemma}

\begin{proof}
Fix \(i\) and list the other coordinates as \(j_1,\ldots,j_{d-1}\).
For any \(u_1,\ldots,u_{d-1}\in U\), choose \(h_t\in L\) with
entries \(u_t\) at \(i\) and \(1\) at \(j_t\). Put \(c_1=h_1\) and
\(c_{t+1}=[c_t,h_{t+1}]\). Since \([g,1]=[1,g]=1\), each step keeps
the previous identity entries and adds one at \(j_{t+1}\). Thus
\[
 (c_t)_i=[u_1,\ldots,u_t],\qquad
 (c_t)_{j_1}=\cdots=(c_t)_{j_t}=1,
\]
where the commutator is left-normed and \([u_1]=u_1\). At the last
step only coordinate \(i\) can be nontrivial. These commutators
topologically generate \(\gamma_{d-1}(U)\), so the closed subgroup
\(L\) contains the copy of \(\gamma_{d-1}(U)\) supported at \(i\).
Taking the product over all \(i\) gives \(\gamma_{d-1}(U)^d\leq L\).

Modulo \(\gamma_{\ell+1}(U)\), the \(\ell\)-fold commutator is
multilinear in the images of its entries in \(U^{\mathrm{ab}}\).
Its values topologically generate the quotient, so the map
\[
 (U^{\mathrm{ab}})^{\otimes\ell}\longrightarrow
 \gamma_\ell(U)/\gamma_{\ell+1}(U)
\]
has dense image. If \(U^{\mathrm{ab}}\) is finite, so are its tensor
powers, and the dense image equals the quotient. Multiplying the
successive indices gives \([U:\gamma_{d-1}(U)]<\infty\), so
\(\gamma_{d-1}(U)\) is open.
\end{proof}

For a sheet \(x\)
at level \(m\), let \(A_x/\mathbb C(x)\) be the full splitting
tower of \(f^j(z)=x\). For a transcendental \(x\), write
\(B_{x,m}\) for the splitting field of \(f^m(z)=f^m(x)\)
over \(\mathbb C(x)\). When \(t=f^m(x)\), this field is \(E_m\),
since \(x\) is one of the roots generating \(E_m\).
Transporting the equations from one sheet to another shows
that the overlap degree
\[
 T_m=[A_x\cap B_{x,m}:\mathbb C(x)]
\]
depends only on \(m\).

Let \(x_i,x_j\) be two distinct first-level sheets and put
\(F_{ij}=\mathbb C(x_i,x_j)\). Their ordered-pair stabilizer
is \(\operatorname{Gal}(E_\infty/F_{ij})\). Each coordinate
section of this stabilizer has open image in \(G\), since the section
map of a single-sheet stabilizer is onto and the ordered-pair
stabilizer has finite index in each single-sheet stabilizer. Goursat's lemma identifies the pair image as a fiber
product over a common quotient \(J_{ij}\). The field description
of this quotient is
\[
 J_{ij}\cong
 \operatorname{Gal}(A_{x_i}F_{ij}\cap A_{x_j}F_{ij}/F_{ij}).
\]
Both fields in the intersection are Galois over \(F_{ij}\).
The restriction map from the Galois group of their compositum
to the product of their groups has image the pairs that agree
on their intersection. This argument applies to the infinite
towers by taking inverse limits.

\begin{lemma}[Pair criterion]\label{lem:pair-criterion}
If \(G\) has FAb and every first-level pair quotient \(J_{ij}\)
is finite, then \(G\) is branch.
\end{lemma}

\begin{proof}
Finiteness of each \(J_{ij}\) makes the section
image of the corresponding ordered-pair stabilizer open in \(G^2\).
Passing to its finite-index subgroup \(S_1\) preserves openness
of the pair image. Choose a common open subgroup \(U\leq G\)
such that every pair projection of \(H\) contains
\(U\times U\). For each distinct \(i,j\) and \(u\in U\), this
gives a tuple with entry \(u\) at \(i\) and entry \(1\) at \(j\).
Lemma~\ref{lem:isolate-coordinates} gives
\(\gamma_{d-1}(U)^d\leq H\), using the closed lower
central series. Since \(U^{\mathrm{ab}}\) is finite,
\(\gamma_{d-1}(U)\) is open. Thus \(H\) is open in
\(G^d\), and Lemma~\ref{lem:finite-level-criteria} gives
branching.
\end{proof}

\begin{lemma}[Descendant pairs]\label{lem:descendant-pairs}
Suppose \(G\) has FAb. If \(J_{ij}\) is infinite for distinct
first-level sheets \(x_i,x_j\), then for every \(m\geq1\)
there are level-\(m\) descendants \(p,q\) of \(x_i,x_j\),
respectively, for which
\[
 [A_pE_m\cap A_qE_m:E_m]=\infty.
\]
\end{lemma}

\begin{proof}
Base change to \(E_m\) preserves the infinitude of the
first-level intersection, since \(E_m/F_{ij}\) is finite.
Over \(E_m\), the tower \(A_{x_i}E_m\) is the compositum of
the towers \(A_pE_m\) for the level-\(m\) descendants \(p\)
of \(x_i\). The analogous statement holds for \(x_j\).
Indeed the roots at and above level \(m\) come from the
descendant towers, and \(E_m\) already contains all roots
up to level \(m\).

We use the following fact about a closed subdirect product \(H'\)
of two finite lists of profinite groups \(U_1,\dots,U_a\)
and \(V_1,\dots,V_b\). Let \(H'_U,H'_V\) be the respective
images and assume \(H'\) has FAb. If every pair projection
to \(U_i\times V_j\) is open, then \(H'\) is open in
\(H'_U\times H'_V\). To prove this, put
\(K'=\ker(H'\to H'_V)\). For a fixed \(i\), the pair
hypothesis gives an open subgroup \(W_i\leq U_i\) such
that every \(u\in W_i\) can occur in coordinate \(i\) with
entry \(1\) in any one specified \(V_j\). Choose such a
tuple for each \(j\). Their left-normed commutator belongs
to \(K'\) and gives the prescribed commutator in coordinate
\(i\). Thus \(\operatorname{pr}_{U_i}(K')\) contains
\(\gamma_b(W_i)\), which is open by FAb and the lower central
series argument in Lemma~\ref{lem:isolate-coordinates}.

Now let \(Q=H'_U/\operatorname{pr}_{H'_U}(K')\), the common
quotient of \(H'_U\) and \(H'_V\), and
\(N_i=\ker(H'_U\to U_i)\). The image of \(N_i\) in \(Q\)
is open because its index is
\([U_i:\operatorname{pr}_{U_i}(K')]\). Let \(W\) be the
intersection of the images of the \(N_i\). Each entry of
an \(a\)-fold commutator in \(W\) lifts to the corresponding
\(N_i\). The resulting commutator lies in
\(\bigcap_iN_i=1\), by normality. Consequently
\(\gamma_a(W)=1\), including the case \(a=1\), when \(W=1\).
The open subgroup \(W\) has FAb and is nilpotent. Its lower
central factors are finite, so \(W\) is finite. It follows
that \(Q\) is finite, which gives the desired openness.

Apply the fact to the Galois group of the compositum of the two
families of descendant towers over \(E_m\). This group is a quotient
of \(S_m=\operatorname{Gal}(E_\infty/E_m)\), so it has FAb.
If all cross-pair intersections were finite over \(E_m\),
the pair projections would be open, and the fact just proved
would give a finite common quotient of the two families.
This contradicts the infinitude of the original intersection
after base change.
\end{proof}

\begin{lemma}[A stabilizer bound]\label{lem:stabilizer-overlap-bound}
Suppose \(G\) has FAb. Let \(x_i\) be a level-\(m\) sheet, and
let \(M/E_m\) be an infinite Galois extension inside \(A_{x_i}E_m\).
Let \(B\leq G_m\) be the stabilizer of \(M\). Then \(|P_f|\geq3\)
and
\[
 [G_m:B]\geq\frac{d^m}{42(|P_f|-2)},
 \qquad
 |Bx_i|\leq 42(|P_f|-2)[L_i:B\cap L_i],
\]
where \(L_i=\operatorname{Gal}(E_m/\mathbb C(x_i))\).
\end{lemma}

\begin{proof}
The action of \(G_m\) on the subfields of \(E_\infty\) Galois over
\(E_m\) is defined by lifting to \(G\). The result is independent
of the lift because \(S_m\) preserves every such field. Write
\(L_i^0=\operatorname{Gal}(E_m/(E_m\cap A_{x_i}))\).
An element of \(L_i^0\) extends to \(A_{x_i}E_m\) as the
identity on \(A_{x_i}\). The extension centralizes
\(\operatorname{Gal}(A_{x_i}E_m/E_m)\) because its conjugation
acts trivially on restrictions to \(A_{x_i}\), which determine
the elements of that group.
It therefore preserves \(M\), so \(L_i^0\leq B\cap L_i\).

Let \(Y,Z\) be the smooth projective curves with fields
\(E_m^{B\cap L_i},E_m^B\), respectively. They fit into
\[
 \mathbb P^1_{x_i}\xleftarrow{\ u\ }Y\xrightarrow{\ h\ }Z,
 \qquad
 a=\deg u=[L_i:B\cap L_i],\qquad
 b=\deg h=[B:B\cap L_i].
\]
Since \(\mathbb C(Y)\subseteq E_m\cap A_{x_i}\), the map \(u\)
is unramified outside \(P_f\). Put \(P_Y=u^{-1}(P_f)\) as a
reduced set. Riemann--Hurwitz for \(u\) gives
\begin{equation}\label{eq:overlap-punctured-hurwitz}
 2g(Y)-2+|P_Y|=a(|P_f|-2).
\end{equation}

Put \(J=\operatorname{Gal}(M/E_m)\) and
\(D=\operatorname{Gal}(M/E_m^B)\). The extension \(M/E_m^B\)
is Galois by the definition of \(B\). The group \(J\) has FAb
as a quotient of the open subgroup \(S_m\), and it is normal
in \(D\). For \(z\in Z\), give \(z\) the weight \(w(z)\)
equal to the gcd of the local degrees \(e_h(y)\) over
\(y\in h^{-1}(z)\setminus P_Y\). When this set is empty put
\(w(z)=\infty\), with \(1/\infty=0\). Only finitely many
weights exceed one, since these points are branch values
of \(h\) or images of \(P_Y\).

The inertia order at \(z\) in \(D/C_D(J)\) divides \(w(z)\)
at every point with finite weight. To see this, lift inertia
to the full tower over \(E_m^B\). For each unmarked \(y\)
over \(z\), the \(e_h(y)\)-th power of a suitably conjugated
inertia generator fixes \(\mathbb C(Y)\). That power acts
trivially on \(A_{x_i}\mathbb C(Y)=A_{x_i}\), since \(y\)
lies outside \(P_Y\), where the pulled-back tower is unramified. It therefore
centralizes \(\operatorname{Gal}(A_{x_i}E_m/E_m)\)
by the same restriction argument as above. On \(M\) this
gives an element of \(C_D(J)\), because the restriction to
\(J\) from \(\operatorname{Gal}(A_{x_i}E_m/E_m)\) is onto.
Taking all unmarked \(y\) gives the gcd bound.

Consequently \(D/C_D(J)\) is a quotient of the profinite
orbifold group of \(Z\) with weights \(w\). An orbifold with
nonnegative Euler characteristic has virtually abelian group.
In that case its quotient \(D/C_D(J)\), and hence the closed
subgroup \(J/Z(J)\), would be virtually abelian. The preimage
of an open abelian subgroup of \(J/Z(J)\) would be nilpotent
of class at most two. FAb would make that subgroup finite,
and hence \(J\) finite, a contradiction. Thus the orbifold
deficit
\[
 \delta=2g(Z)-2+\sum_{z\in Z}(1-1/w(z))
\]
is positive. Its minimum positive value is \(1/42\), achieved
by the sphere signature \((2,3,7)\).

Over \(z\), at most \(b/w(z)\) points of \(Y\) are unmarked,
since their local degrees are multiples of \(w(z)\) when
\(w(z)\) is finite. This holds also for \(w(z)=\infty\),
when there are no unmarked points over \(z\).
The ramification contribution \(b-|h^{-1}(z)|\) at \(z\) is
therefore at least
\(b(1-1/w(z))-|P_Y\cap h^{-1}(z)|\).
Summing and applying Riemann--Hurwitz for \(h\) gives
\(b\delta\leq 2g(Y)-2+|P_Y|\). By
\eqref{eq:overlap-punctured-hurwitz} and \(\delta\geq1/42\),
this gives \(b\leq42a(|P_f|-2)\) and implies \(|P_f|\geq3\).
Finally \(b=|Bx_i|\) and \(b/a=|B|/|L_i|\), while
\([G_m:L_i]=d^m\). These identities give both bounds.
\end{proof}

\begin{lemma}[Bounded bidegree]\label{lem:bounded-degree-equality-components}
Let \(f\) be a non-special complex rational map of degree greater
than one. For any integer \(k\), the curves \(f^m(z)=f^m(w)\),
\(m\geq1\), have only finitely many distinct irreducible components
of bidegree at most \((k,k)\).
\end{lemma}

\begin{proof}
Suppose there are infinitely many distinct such components \(C_j\),
with \(C_j\) contained in the equality curve at level \(m_j\).
The first projection from the normalization of each \(C_j\)
has degree at most \(k\), and the genus is at most \((k-1)^2\).
Riemann--Hurwitz therefore gives a uniform bound on the number
of branch values of that projection. After taking a subsequence,
these finite branch sets converge to a finite set. Choose a
disk \(U\) meeting the Julia set \(J_f\) whose closure avoids
the limit set. For all sufficiently large \(j\), the first
projection over \(U\) is then unramified. An inverse branch
gives a holomorphic map \(\sigma_j:U\to\mathbb P^1\) with
graph in \(C_j\).

The identity \(f^{m_j}\circ\sigma_j=f^{m_j}|_U\) gives
\(\sigma_j^{-1}(J_f)=J_f\cap U\) by complete invariance.
Writing \(\mu_f\) for the maximal entropy measure, the
same identity and \(f^*\mu_f=d\mu_f\) give
\(\sigma_j^*\mu_f=\mu_f|_U\). Here pullback is functorial
because the measure has continuous local potentials. The
local Julia symmetry finiteness theorem
\cite[Corollary~2.4]{dujardin-favre-gauthier}
now gives only finitely many maps \(\sigma_j\).
But a graph over \(U\) is contained in at most one irreducible
algebraic curve, which contradicts the choice of the \(C_j\).
\end{proof}

\begin{lemma}[Bounded overlap implies branching]
\label{lem:bounded-overlap-branch}
Suppose \(f\) is non-special, \(G\) has FAb, and the degrees
\([A_x\cap B_{x,m}:\mathbb C(x)]\) are uniformly bounded in \(m\).
Then \(G\) is branch.
\end{lemma}

\begin{proof}
Suppose a first-level pair quotient is infinite.
Lemma~\ref{lem:descendant-pairs} gives, at each level \(m\),
two sheets \(x_i,x_j\) in the two different first-level subtrees
such that \(M=A_{x_i}E_m\cap A_{x_j}E_m\) is infinite over \(E_m\).
Use the notation \(B,L_i,L_i^0\) of
Lemma~\ref{lem:stabilizer-overlap-bound}.
The normalized component corresponding to the ordered pair
has function field \(\mathbb C(x_i,x_j)\). Its projection
degree to the \(x_i\)-line is \(k_m=|L_i x_j|\). Its two
projection degrees are equal, since composing either
projection with \(f^m\) gives the same map to the target line.
By counting cosets of \(L_i^0\) in \(L_i\),
\[
 k_m\leq [L_i:L_i^0]\,|L_i^0 x_j|
      \leq T_m\,|B x_j|.
\]
Indeed \(L_i^0\leq B\) and \([L_i:L_i^0]=T_m\).
The stabilizer bound applied with supporting sheet \(x_j\)
gives \(|Bx_j|\leq42(|P_f|-2)[L_j:B\cap L_j]\).
Since \(L_j^0\leq B\cap L_j\), it follows that
\[
 k_m\leq42(|P_f|-2)T_m^2.
\]
By hypothesis these bidegrees are uniformly bounded.

The two sheets have different first-level ancestors, namely
\(f^{m-1}(x_i)\ne f^{m-1}(x_j)\). Hence \(m\) is the least
iterate for which the corresponding component satisfies
\(f^m(z)=f^m(w)\). The components constructed as \(m\) varies
are therefore distinct. Lemma~\ref{lem:bounded-degree-equality-components}
gives a contradiction. All first-level pair quotients are finite,
so Lemma~\ref{lem:pair-criterion} gives branching.
\end{proof}

\section{Proof of the main theorem}

\begin{proof}[Proof of Theorem~\ref{thm:fixed-level-growth}]
By Lemma~\ref{lem:finite-level-criteria}, it suffices to prove that
\(G\) is branch under the assumption that \(G\) has FAb.
For a power, signed Chebyshev, or Latt\`es map, the action comes from
an affine action on the orbifold universal cover. Its translation
subgroup is abelian and of finite index (of rank one in the first
two cases and rank two in the third)~\cite{milnor,nekrashevych-ssg}. Its image has abelian closure
of finite index in \(G\). Since \(G\) acts transitively at every
level, it is infinite. These maps therefore fail FAb, and we may
assume that \(f\) is non-special in the sense of
\cite{pakovich-semiconjugate}.

\emph{The overlap subgroup.}
Use the towers \(A_x\) and \(B_{x,m}\) of
Lemma~\ref{lem:bounded-overlap-branch}, and put
\[
 B_x=\bigcup_{m\geq1}B_{x,m},\qquad
 D_x=A_x\cap B_x,\qquad U_x=\operatorname{Gal}(A_x/D_x).
\]
The isomorphism \(\mathbb C(x)\to\mathbb C(y)\) sending \(x\) to \(y\)
extends to the algebraic closures
and transports both towers by their defining equations. In
particular, the identifications on the inverse-iterate tower
coming from base paths transport \(U_x\) to \(U_y\).
Changing the paths conjugates the resulting groups. They are normal
because both towers are Galois. Write \(U\triangleleft G\) for this
closed subgroup in tree coordinates.

If \(U=1\), then \(A_x\subseteq B_x\), so some \(B_{x,m}\) contains
all roots of \(f(z)=x\). Over \(t=f^m(x)\), the field \(B_{x,m}\)
is \(E_m\), since it is generated by the level-\(m\) sheets, including
\(x\). Normality of \(E_m/\mathbb C(t)\) and transitivity on
level \(m\) then put all the children of all level-\(m\) sheets
in \(E_m\). This gives \(E_m=E_{m+1}\) and \(S_m=S_{m+1}\).
By self-similarity, the first-level sections of any element of
\(S_{m+1}\) are in \(S_m=S_{m+1}\), so the element is in
\(S_{m+2}\). Induction gives \(S_m=S_{m+r}\) for all \(r\geq0\).
Faithfulness thus gives \(S_m=1\), contrary to transitivity on
arbitrarily large levels. Hence \(U\ne1\).

Let \(f(y)=x\) and let \(v\) be the corresponding first-level
vertex. Then \(A_y\subseteq A_x\), and
\(f^m(z)=f^m(y)\) holds exactly when
\(f^{m-1}(f(z))=f^{m-1}(x)\). Thus \(B_y\) over \(B_x\) is the
compositum of the splitting fields of \(f(z)=w\), where \(w\)
ranges through the equal-iterate fibers defining \(B_x\), including
\(w=x\). By restriction to these splitting fields, \(B_y/B_x\)
is Galois and its group has exponent dividing \(e=d!\).

Write \(V_v=\operatorname{Stab}_G(v)\) and let \(\operatorname{sec}_v\)
be its section map. The fixed field in \(A_y\) of the section
image of \(U\cap V_v\) is \(A_y\cap D_x\mathbb C(y)\), by restriction
from \(A_x\) after fixing \(y\). This field lies in \(D_y\), since
\(D_x\subseteq B_x\subseteq B_y\) and \(y\in B_y\).
Conversely, an element of \(U_x\) fixing \(y\) extends to
\(A_xB_x\) as the identity on \(B_x\), since the actions agree
on \(D_x\). Extend it to the algebraic closure. It preserves
\(A_y\), \(B_y\), and \(D_y\). By the exponent bound for
\(\operatorname{Gal}(B_y/B_x)\), the restriction to \(D_y\) has
order dividing \(e\). In tree coordinates,
\begin{equation}\label{eq:fab-overlap-section}
 U\leq \operatorname{sec}_v(U\cap V_v),\qquad
 \operatorname{sec}_v(U\cap V_v)/U
 \text{ has exponent dividing }e.
\end{equation}

\emph{Closure under sections.}
Set \(U_0=U\) and \(U_{r+1}=\operatorname{sec}_v(U_r\cap V_v)\).
By the surjectivity of \(V_v\to G\), the images are closed and normal.
First-level transitivity and the section rule for conjugation show
that they are independent of \(v\). By
\eqref{eq:fab-overlap-section} the sequence is increasing and
\(U_r/U\) has exponent dividing \(e^r\). Indeed, for the exponent
induction, the \(e^r\)-th power of a lift in \(U_r\cap V_v\) lies
in \(U\cap V_v\), whose sections have exponent dividing \(e\)
modulo \(U\). Set \(N=\overline{\bigcup_{r\geq0}U_r}\).
Taking closures in the recursion, using the openness of \(V_v\)
and continuity of the section map, gives
\begin{equation}\label{eq:fab-overlap-closed-sections}
 \operatorname{sec}_v(N\cap V_v)=N
 \qquad\text{for every first-level vertex }v.
\end{equation}

Suppose \(G/U\) is infinite. By Lemma~\ref{lem:just-infinite-quotient},
fix one just infinite quotient \(Q\) of \(G/U\). For each \(r\),
the image of \(U_r\) in this same \(Q\) is closed normal and has
exponent dividing \(e^r\). A nontrivial image would be open and
hence topologically finitely generated, since \(Q\) is
topologically finitely generated. By Zelmanov's restricted Burnside
theorem the orders of its finite quotients would be uniformly bounded,
so the image would be finite~\cite{zelmanov-burnside}. An infinite
profinite group has no finite open subgroup. Thus the same map
to \(Q\) kills every \(U_r\), and by continuity it kills \(N\).
In particular, \(G/N\) has the infinite quotient \(Q\).

\emph{Transitivity of the section closure.}
Since \(N\) contains \(U\ne1\), \eqref{eq:fab-overlap-closed-sections}
forces its first-level action to be nontrivial. Otherwise all its
sections would fix the first level and \(N\) would fix every level.
Write \(b>1\) for the common size of its first-level orbits, which
is uniform by normality and transitivity of \(G\). At level \(m\),
the \(N\)-orbits are blocks for \(G\). For a chosen sheet \(z\),
write \(L\) for its stabilizer in \(G_m\) and \(N_m\) for the image
of \(N\). The block stabilizer is \(N_mL\). By Galois
correspondence and L\"uroth's theorem,
\(E_m^{N_mL}=\mathbb C(h_m(z))\) for a rational function \(h_m\).
Thus \(h_m\) is a right factor of \(f^m\), with the blocks as its
generic fibers within each fiber of \(f^m\). We use the fact that a
rational function constant on generic fibers of a finite map factors
through that map, by the function-field correspondence. Each block meets
\(b\) first-level subtrees. Its intersection with each is an orbit
of the corresponding vertex stabilizer in \(N\). By
\eqref{eq:fab-overlap-closed-sections}, that intersection is a
depth-\((m-1)\) orbit of \(N\) in subtree coordinates. Induction
gives \(\deg h_m=[N_mL:L]=b^m\).

The parent map \(z\mapsto f(z)\) sends a level-\((m+1)\) block
into a level-\(m\) block. Hence \(h_m\circ f\) is constant on
generic fibers of \(h_{m+1}\), giving the first factorization below.
For the second, take a generic pair with \(h_m(z)=h_m(z')\) and
set \(x=f^m(z)=f^m(z')\). Over the root \(f(x)\), these are
level-\((m+1)\) leaves inside the subtree at the first-level sheet
\(x\). There they lie in the same depth-\(m\) orbit of \(N\),
which is unchanged under a change of base paths by normality.
By \eqref{eq:fab-overlap-closed-sections}, an element of \(N\)
fixing \(x\) moves \(z\) to \(z'\). Hence
\(h_{m+1}(z)=h_{m+1}(z')\), and \(h_{m+1}\) factors through
\(h_m\). The two identities are
\[
 h_m\circ f=\eta_{m+1}\circ h_{m+1},
 \qquad h_{m+1}=\kappa_{m+1}\circ h_m.
\]
Putting \(F_m=\eta_{m+1}\circ\kappa_{m+1}\) gives
\(F_m\circ h_m=h_m\circ f\), with \(\deg F_m=d\).

Apply Pakovich's theorem with the fixed right-hand map
\(f\)~\cite[Theorem~1.1]{pakovich-semiconjugate}. Each \(h_m\) has the
form \(\mu\circ X_j\circ f^k\), with \(\mu\) M\"obius, \(k\geq0\),
and the possible \(X_j\) in a finite list. Since \(\deg h_m=b^m\),
some \(h_m\) has \(k\geq1\), so \(f\) is a right factor of \(h_m\).
All siblings over a given level-\((m-1)\) parent then lie in one
\(N\)-orbit. An element moving one sibling to another fixes their
parent, and its section there belongs to \(N\) by repeated
application of \eqref{eq:fab-overlap-closed-sections}. Thus the
first-level action of \(N\) is transitive. To pass from one level to
the next, first match the first-level vertices and then match the
remaining words in the target subtree using the surjective section
map in \eqref{eq:fab-overlap-closed-sections}. This gives transitivity
at every level.

\emph{Bounded overlap.}
By Lemma~\ref{lem:level-transitive-normal-open}, \(N\) is open
in \(G\). This contradicts the infinite quotient \(Q\) of
\(G/N\) if \(G/U\) is infinite. Thus \(U\) is open, and
\([A_x\cap B_{x,m}:\mathbb C(x)]\leq [G:U]\) for every \(m\).
Lemma~\ref{lem:bounded-overlap-branch} gives branching.
\end{proof}

\section{Constant fields}
\label{sec:constant-fields}

Let \(f\in K(z)\) be PCF over a number field \(K\).
Write \(F_n\) for the splitting field of \(f^n(z)-t\) over \(K(t)\),
put \(F_\infty=\bigcup_n F_n\), and set
\(C_\infty=F_\infty\cap\overline K\). The geometric action is the
action of \(\operatorname{Gal}(F_\infty\overline K/\overline K(t))\).
By base change from \(\overline K\) to \(\mathbb C\) this is the
same action as the one used in Theorem~\ref{thm:fixed-level-growth}.
Restriction gives the exact sequence
\[
 1\longrightarrow G\longrightarrow
 \operatorname{Gal}(F_\infty/K(t))
 \longrightarrow \operatorname{Gal}(C_\infty/K)\longrightarrow 1.
\]

\Needspace{6\baselineskip}
\begin{proof}[Proof of Corollary~\ref{cor:arithmetic-growth}]
Theorem~\ref{thm:fixed-level-growth} proves \((1)\Rightarrow(2)\).
To prove \((2)\Rightarrow(3)\), suppose that \(k=C_\infty\) is a
number field and fix the level \(m\) in \((2)\). We construct the
curve corresponding to \(S_m\).
Let \(X=\mathbb P^1_k\setminus P_f\), where the Galois-invariant set
\(P_f\) is removed as a reduced closed subscheme. The arithmetic
monodromy map of the tower over \(X\) is
\[
 \theta:\pi_1(X)\twoheadrightarrow
 \operatorname{Gal}(F_\infty/k(t))=G .
\]
The geometric monodromy map \(\pi_1(X_{\bar k})\to G\) is also onto
because \(k\) is the full constant field of \(F_\infty\).
The transitive \(\pi_1(X)\)-set \(G/S_m\) furnished by \(\theta\)
defines a finite étale cover \(Y\to X\). The geometric monodromy
acts transitively on the same coset set, so \(Y\) is geometrically
connected. Since the cover is finite étale over a smooth curve of
finite type over \(k\), \(Y\) is smooth and of finite type over \(k\).
Taking stabilizers of the identity coset gives compatible
surjections \(\pi_1(Y)\to S_m\) and \(\pi_1(Y_{\bar k})\to S_m\).

For such a curve over a number field, Katz--Lang finiteness says
that
\[
 D_Y=\ker\!\left(\pi_1(Y)^{\mathrm{ab}}\longrightarrow
         \operatorname{Gal}(\bar k/k)^{\mathrm{ab}}\right)
\]
is finite \cite[Theorem~1]{katz-lang}. This kernel is the image of
\(\pi_1(Y_{\bar k})^{\mathrm{ab}}\) in \(\pi_1(Y)^{\mathrm{ab}}\),
by the fundamental-group exact sequence and right exactness of
abelianization. The surjection
\(\pi_1(Y)^{\mathrm{ab}}\to S_m^{\mathrm{ab}}\) maps \(D_Y\) onto
\(S_m^{\mathrm{ab}}\), since its composite with geometric
abelianization is onto. This contradicts the infinitude of
\(S_m^{\mathrm{ab}}\) in \((2)\).

For \((3)\Rightarrow(1)\), bounded \(I_n\) would make \(G\) branch
by Lemma~\ref{lem:finite-level-criteria}. Fari\~na-Asategui's theorem
would then give \([C_\infty:K]<\infty\)
\cite[Theorem~2(ii)]{farina-asategui}.
\end{proof}

\section*{Funding}

The author acknowledges support from the National Science and Technology
Council (Taiwan) under grant NSTC~\mbox{113-2115-M-008-012-MY3}.

\end{document}